\documentclass[11pt]{amsart}
\usepackage[T1]{fontenc}
\usepackage{lmodern,amsmath,amsthm,amssymb,microtype}
\usepackage[margin=1in]{geometry}
\usepackage{booktabs,graphicx,tabularx,placeins}
\usepackage[table]{xcolor}
\definecolor{proved}{HTML}{EBFCE8}
\usepackage[colorlinks=true,linkcolor=black,citecolor=black,urlcolor=blue]{hyperref}
\newtheorem{theorem}{Theorem}[section]
\renewcommand{\qed}{\hfill\qedsymbol}
\newcommand{\proofGuideTag}{v1.94}
\edef\proofGuideURL{https://github.com/david44hello/paper_erdos-1974-distance-product/tree/\proofGuideTag/lean}

\newcommand{\R}{\mathbb R}
\newcommand{\vol}{\operatorname{vol}_d}
\title[Erd\H{o}s's 1974 distance-product volume problem resolved]{Erd\H{o}s's 1974 distance-product volume problem resolved: the ball is always the unique maximizer in $d\ge2$}
\author{Dave Goel}
\begin{document}
\maketitle
{\centering\small First version: November 19, 2026. This version: December 3, 2026.\par\medskip}
\begin{abstract}
We consider the set of all points of $\R^d$ whose distances to $n$ given
points have product at most one. Erd\H{o}s (1974) asks how large its volume can be.
We show that in every dimension $d\ge3$, and for every integer $n\ge1$,
this volume is at most that of the unit ball.
Equality holds only and exactly when all $n$ given points coincide.
This completely answers Erd\H{o}s's question; in the plane, the same
statement is P\'olya's theorem of 1928.
In fact we settle a more general problem, with weighted points.
Our theorem also shows that the two-point counterexample in dimension
three, reported by Erd\H{o}s in 1976 and repeated in 2018 and 2026,
cannot exist.
Our second theorem is a stability estimate in dimension
three: if such a set falls short of the maximal volume by a small
fraction $D$, it still contains a ball of radius at least $1-D-o(D)$ as
$D$ tends to zero, uniformly in the number, weights and positions of the
points.\footnotemark[1]
The coefficient one is sharp. These results are verified in Lean.\footnotemark[2]
\end{abstract}
\footnotetext[1]{\raggedright Expanded version, with further results~\cite{expanded}: \url{https://hexagonmath.org/2611.00701}}
\footnotetext[2]{\raggedright Theorems~\ref{thm:volume} and~\ref{thm:radius} are proved in Lean~4 from Lean's three standard axioms and known results~\cite{proofguide}, checked with \texttt{lake comparator}, and registered on Palomar (\url{https://palomar-registry.org/entry?id=PALOMAR-2026-11-29-000144&version=1}); Lean source: \expandafter\url\expandafter{\proofGuideURL}}
\setcounter{footnote}{2}

\section{The volume problem}

Fix a dimension $d\ge2$ and a number $n\ge1$. Place $n$ points $a_1,\ldots,a_n$, called marks, anywhere in $\R^d$; marks may coincide.
Let $E$ consist of the points $x$ for which $|x-a_1|\cdots|x-a_n|\le1$.
\emph{How large can the volume of $E$ be, and which placements of the $n$ marks attain the maximum?}
Erd\H{o}s's question dates from 1974; it is Problem~4.23 in the 2018 list of Hayman and Lingham~\cite[Problem~4.23, Tables~1--2]{hayman}.

If all $n$ marks lie at one point $a$, the product is $|x-a|^n$, and $E$
is the closed unit ball about $a$. We write $\omega_d$ for its volume;
thus $\omega_3=4\pi/3$. We prove that, in every dimension $d\ge3$ and for every $n$, the
largest volume of $E$ is $\omega_d$, and that every placement in which
the marks do not all coincide gives strictly less volume
(Theorem~\ref{thm:volume}). In fact we settle a more general problem:
Theorem~\ref{thm:volume} allows the marks to carry different weights.
Erd\H{o}s's problem is the case of equal weights.

\begin{figure}[!ht]
\centering
\includegraphics[width=.77\linewidth]{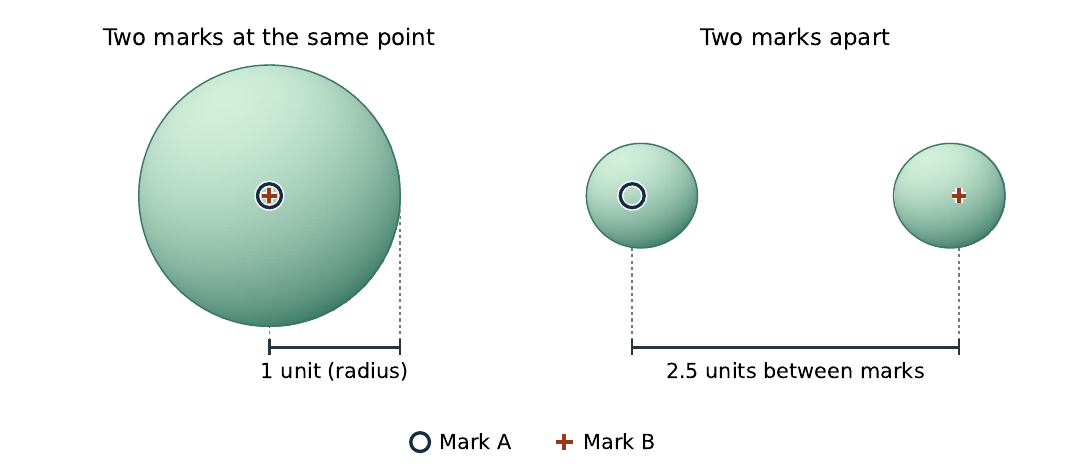}
\par\smallskip
{\small\begin{tabularx}{\linewidth}{l>{\raggedright\arraybackslash}X>{\raggedright\arraybackslash}X}
\toprule & The two marks coincide & The two marks are distinct\\ \midrule
Earlier status & \cellcolor[HTML]{D4D4D8}Ball volume $4\pi/3$ known; is it maximal? &
\cellcolor[HTML]{D4D4D8}A larger volume was reported, incorrectly, for a distinct pair\\
Theorem~\ref{thm:volume} & \cellcolor[HTML]{EBFCE8}Yes: maximum volume $4\pi/3$ &
\cellcolor[HTML]{EBA2A2}No: every distinct pair gives less\\
\bottomrule
\end{tabularx}}
\caption{Two marks in dimension three, drawn to the same scale. Left: the
marks coincide, and the region is the unit ball. Right: the marks are
$2.5$ units apart, and the region splits into two pieces whose combined
volume is less than that of the unit ball. The separation $2.5$ is our choice; Erd\H{o}s's report gave
no separation.}\label{fig:regions}
\end{figure}
\FloatBarrier

\begin{center}
\small
\begin{tabularx}{\linewidth}{@{}XX@{}}
\toprule
\textbf{Best result before this paper} & \textbf{New result}\\
\midrule
\multicolumn{2}{@{}p{\linewidth}@{}}{\emph{What is the largest volume of $E$, for $n$ marks in dimension $d\ge2$, and when is it attained?}}\\[.3em]
Known only for $d=2$ (P\'olya~\cite{polya}). Listed as open for $d\ge3$~\cite[Problem~4.23]{hayman}, \cite[abstract]{ferudun}. &
Fully resolved for all $d\ge2$ and $n\ge1$: the maximum is $\omega_d$, attained exactly when all marks coincide.\\[.4em]
\midrule
\multicolumn{2}{@{}p{\linewidth}@{}}{\emph{Can two distinct marks in dimension three give more volume than the unit ball?}}\\[.3em]
Reported possible, incorrectly. Erd\H{o}s wrote in 1976 that Piranian had a
counterexample~\cite{erdos}. Hayman and Lingham repeated this in
2018~\cite{hayman}, and Ferudun in 2026~\cite{ferudun}. &
No. Every pair of distinct marks gives volume strictly less than
$4\pi/3$. The reported counterexample does not exist.\\
\bottomrule
\end{tabularx}
\end{center}

To see how the dimension enters the problem, take two marks
at distance $2t$ from each other, with $0<t\le1$, and let $m$ be their
midpoint. A point on the line through the marks, at distance $s$ from
$m$, has distances $|s-t|$ and $s+t$ to the marks, with product
$|s^2-t^2|$. This product is at most one exactly when $t^2-1\le s^2\le t^2+1$.
Since $t^2\le1$, the left inequality always holds, so the product is at
most one exactly when $s\le\sqrt{1+t^2}$. So
along that line $E$ reaches to distance $\sqrt{1+t^2}$ from $m$, which
is more than one. A point at distance $b$ from $m$, on a line through
$m$ perpendicular to the first, has distance $\sqrt{b^2+t^2}$ to each
mark, with product $b^2+t^2$. So through the midpoint $m$ the region $E$
reaches sideways only to distance $\sqrt{1-t^2}$, which is less than one.
Separating the marks therefore makes the region longer along their line
and thinner across it at the middle, in each of the $d-1$ perpendicular
directions. Whether the volume grows or shrinks as a result depends on
the dimension.
\begin{itemize}\setlength{\itemsep}{1pt}
\item \emph{The real line, $d=1$.} For two marks, the greatest length is $2\sqrt2$,
attained when the marks are two units apart. Indeed, for $0\le t\le1$ the region
is a single interval of length $2\sqrt{1+t^2}$. Its length increases from two
when the marks coincide to $2\sqrt2$ when the marks are at $-1$ and $1$.
For $t>1$ the region splits into two intervals. Their total length is
\[
 2\bigl(\sqrt{t^2+1}-\sqrt{t^2-1}\bigr)
 =\frac{4}{\sqrt{t^2+1}+\sqrt{t^2-1}}<2\sqrt2.
\]
So separating the marks by more than two units makes the total length of the region smaller.
\item \emph{The plane, $d=2$.} The unit disc is the best region.
P\'olya proved in 1928 that, for every $n$ and every placement of the
marks, the area of $E$ is at most $\pi$, with equality only when all the
marks coincide~\cite[Satz~II, p.~280]{polya}.
\item \emph{Every dimension $d\ge3$.} The unit ball is the best region:
by Theorem~\ref{thm:volume}, the volume of $E$ is at most $\omega_d$,
with equality only when all the marks coincide.
\end{itemize}

In three dimensions, Erd\H{o}s at first expected the unit ball to have
the largest volume~\cite[\S4]{erdos}. A single mark always gives a unit
ball, so two marks are the first case in which the placement matters.

In 1976, Erd\H{o}s reported that Piranian had found a two-point counterexample to the claim that the unit ball maximizes volume in three dimensions~\cite[\S4, pp.~350--351]{erdos}.
Erd\H{o}s gave neither the configuration nor a volume calculation.
That report is incorrect: the counterexample cannot possibly exist. In the proof of Theorem~\ref{thm:volume}, we show that every pair of distinct marks gives volume strictly less than $4\pi/3$, the volume attained when the two marks coincide.
We know of no publication before the present paper that explicitly corrected Erd\H{o}s's report.
Hayman and Lingham repeated the report in 2018~\cite[Problem~4.23, p.~79]{hayman}.
Ferudun repeated it in 2026, in a summary of Hayman and Lingham's Problem~4.23~\cite[\S1.1, p.~1]{ferudun}.

Problem~4.23 asks a second question as well: whether $E$, when it is
connected, lies in a ball of radius two. Ferudun answered that covering
question, in every dimension~\cite[Theorem~1.1]{ferudun}. The present
paper concerns the volume question only.

We state Theorem~\ref{thm:volume} in the more general form, with weighted marks. Give each
mark $a_j$ a weight $w_j>0$, with the weights summing to one. The
product of the distances is replaced by their weighted geometric mean
$G$, which is compared with an arbitrary threshold $R>0$.
Erd\H{o}s's region is the case of equal weights $w_j=1/n$ and $R=1$,
because the product of $n$ distances is at most one exactly when their
geometric mean is at most one. Thus $E=E_1$ in the notation of the
theorem.

\begin{theorem}\label{thm:volume}
Let $d\ge3$, let $a_1,\ldots,a_n\in\R^d$ with $n\ge1$, and let
$w_1,\ldots,w_n>0$ have sum one. For $R>0$ put
\[
 G(x)=\prod_{j=1}^n |x-a_j|^{w_j},\qquad
 E_R=\{x:G(x)\le R\}.
\]
Write $\omega_d$ for the volume of the unit ball in $\R^d$. Then
$\vol(E_R)\le \omega_d R^d$, with equality exactly when the $a_j$
coincide. In particular, for $d=3$, $w_j=1/n$ and $R=1$, the maximum
in Erd\H{o}s's problem is $4\pi/3$.
\end{theorem}

For equal weights and $R=1$, Theorem~\ref{thm:volume} answers
Erd\H{o}s's volume question in every dimension $d\ge3$: the largest
volume is $\omega_d$, and it is attained exactly when all marks lie at
one point.

We first treat two marks in dimension three, the case of the reported counterexample,
by applying P\'olya's planar theorem to each cross-section. We then give two proofs of
Theorem~\ref{thm:volume}: a direct proof by flux across level surfaces, which follows Talenti's rearrangement method~\cite{talenti}, and a second proof that combines electrostatics and isoperimetric geometry.
The second proof rests on Clark and Laugesen's moment theorem for Newtonian equilibrium measures~\cite[Theorem~1.1]{clark} and on the classical isocapacitary inequality; the volume bound also follows from a sharp weak estimate of Tang and Wang~\cite{tang}.
Neither paper mentions Erd\H{o}s's question.
Section~\ref{sec:inradius} proves our second theorem: in three dimensions, a region with nearly the maximum volume contains a ball of nearly the full radius, with a sharp first-order estimate (Theorem~\ref{thm:radius}).

\subsection*{Two marks in dimension three: a short proof}
Let the two marks be
distinct, and choose coordinates in which both lie in the horizontal
plane of height zero. Take a point at height $h$, and let $u$ and $v$
be the distances from its vertical projection onto the horizontal plane
to the two marks. The distances from the
point itself to the marks are $\sqrt{u^2+h^2}$ and $\sqrt{v^2+h^2}$, and
the square of their product is
\[
 (u^2+h^2)(v^2+h^2)=(uv+h^2)^2+h^2(u-v)^2.
\]
For a point of the region the left side is at most one. The right side is
at least $(uv+h^2)^2$, so $uv+h^2\le1$, that is, $uv\le1-h^2$.
Hence the region has no point at a height $h$ with $|h|>1$, and for $|h|<1$ its
horizontal slice at height $h$ lies in the planar region $uv\le1-h^2$.
Identify the horizontal plane with the complex plane, and let $F$ be the
monic quadratic polynomial whose zeros are the two marks. If $z$ is the
vertical projection of the point, read as a complex number, then
$uv=|F(z)|$. P\'olya's theorem~\cite[Satz~II, p.~280]{polya} states that, for a
monic polynomial $P$ of degree $n$ and every $R>0$, the region
$|P(z)|\le R$ has area at most $\pi R^{2/n}$, with equality only when
$P(z)=(z-c)^n$ for some complex number $c$. (In this statement $n$ is
the degree and $R$ is a bound on $|P|$; $R$ is not the threshold of
Theorem~\ref{thm:volume}.) For $P=F$, with $n=2$ and $R=1-h^2$, the planar region
$uv\le1-h^2$ has area at most $\pi(1-h^2)$, and strictly less because
the two marks are distinct. P\'olya's bound holds for the whole planar
region, including both pieces if the region is disconnected. It therefore
holds for the whole slice.
The slice of the unit ball at the same height has area exactly $\pi(1-h^2)$.
Integrating the slice areas over $-1<h<1$ shows that the region has volume
strictly below $4\pi/3$. Hence no
two distinct marks give as much volume as the unit ball.

Erd\H{o}s, Herzog and Piranian restate P\'olya's theorem for the open
region $|P(z)|<1$~\cite[p.~134]{planar}. For the two marks used here, the same bound follows from that form:
apply it to the monic quadratic $F(\sqrt R\,z)/R$, scale back, which multiplies the area by $R$, and note that the boundary $|F(z)|=R$ has area zero.
Indeed, write $z=x_1+ix_2$ with $x_1$ and $x_2$ real. For fixed $x_1$,
$|F(x_1+i x_2)|^2$ is a monic quartic polynomial in $x_2$, so it equals
$R^2$ at no more than four points of the vertical line through $x_1$.
Hence the boundary has area zero by Fubini's theorem.

\subsection*{Why the separated marks in Figure~\ref{fig:regions} give two pieces}
Write a point as
$(s,y)\in\R\times\R^2$ and put the marks at $(\pm t,0)$ with $t=5/4$.
The square of the product of the two distances is
\[
 (s^2-t^2)^2+2(s^2+t^2)|y|^2+|y|^4 .
\]
For fixed $s$ this expression increases with $|y|$, so it decreases along
the whole segment from $(s,y)$ to $(s,0)$ whenever $y\ne0$. On the axis the region occupies precisely
$3/4\le |s|\le\sqrt{41}/4$. Each point of the region can therefore be
joined inside the region to the mark on the same side of the plane $s=0$, first by the
transverse segment and then along the axis. No point of the plane $s=0$
belongs to the region, because there the expression equals
$(t^2+|y|^2)^2\ge t^4>1$. This plane separates the two halves.

\subsection*{First proof: flux across level surfaces}
The idea is to enclose $E_R$ in a larger set, a superlevel set of the
Newtonian potential of the marks, and to show that the volume of this
larger set is at most $\omega_dR^d$. When two marks lie at different
points, the larger set contains an open ball that $E_R$ misses, and this
gives the strict inequality.
At each mark $a_j$ place a point charge of size $w_j$; from now on we
also call the marks \emph{charges}. Write
$U(x)=\sum_j w_j|x-a_j|^{2-d}$, and set $U=+\infty$ at each charge.
The arithmetic--geometric mean inequality gives $U(x)\ge G(x)^{2-d}$
away from the charges. At a point of $E_R$ that is not a charge we have
$G\le R$, and the exponent $2-d$ is negative, so $U\ge G^{2-d}\ge R^{2-d}$.
At a charge $U$ is infinite. Hence $E_R\subset\{U\ge R^{2-d}\}$.

For $\lambda>0$ let $W(\lambda)=\vol\{U\ge\lambda\}$ and define
$r(\lambda)>0$ by $W(\lambda)=\omega_d r(\lambda)^d$. Thus $r(\lambda)$
is the radius of the ball that has the same volume as the superlevel set
$\{U\ge\lambda\}$. Each superlevel set is bounded and contains a
neighborhood of each charge. At a regular value $\lambda$, let $A(\lambda)$
denote the area of its boundary, the level surface $\{U=\lambda\}$. Because $U$ is
harmonic away from the charges,
\[
 \int_{U=\lambda}|\nabla U|\,dS=d(d-2)\omega_d.
\]
Indeed, merge charges that sit at the same point, and remove from the
superlevel set a small ball about each of the resulting charges. On the
level surface the outward normal derivative of $U$ is $-|\nabla U|$.
Through each small sphere, in the direction of the normal that points toward
its center, the term of $U$ that is singular at the center has flux
$d(d-2)\omega_d$ times the size of the charge at that center, and every
other term has flux zero. The sizes of the charges sum to one, so the
divergence theorem gives the identity.

For $0<\kappa\le\lambda<\infty$, call the set where $\kappa\le U\le\lambda$
a \emph{slab}. On every slab, $U$ is smooth and its critical set has
volume zero. To see this, note that $U$ is analytic and nonconstant
on the connected complement of the charges, so at least one of its partial
derivatives is not identically zero there. That derivative is again
analytic, so its zero set has volume zero; and this zero set contains the
critical set. The same argument applied to
$U-\lambda$ shows that each level set $\{U=\lambda\}$ has volume zero.
The coarea formula on the slab, applied away from the critical set, shows
that $W$ is locally absolutely continuous and that
$-W'(\lambda)=\int_{U=\lambda}|\nabla U|^{-1}\,dS$ for almost every $\lambda$.
By Sard's theorem, almost every $\lambda$ is a regular value. For almost every $\lambda$ we therefore have
\[
 (d\omega_d r(\lambda)^{d-1})^2\le A(\lambda)^2
 \le d(d-2)\omega_d\,(-W'(\lambda)).
\]
The first inequality is the isoperimetric inequality for the set
$\{U\ge\lambda\}$, whose volume is $\omega_d r(\lambda)^d$. The second is
the Cauchy--Schwarz inequality
$A(\lambda)^2\le\int_{U=\lambda}|\nabla U|\,dS\cdot\int_{U=\lambda}|\nabla U|^{-1}\,dS$,
combined with the flux identity and the formula for $-W'(\lambda)$.
Substituting $W=\omega_d r^d$, so that $-W'=-d\omega_d r^{d-1}r'$, and
cancelling gives $-(d-2)r^{1-d}r'\ge1$, that is, $(r^{2-d})'\ge1$ almost
everywhere.
As $\lambda$ decreases to zero the superlevel sets exhaust $\R^d$, so
$r(\lambda)^{2-d}\to0$. Since $W$ is locally absolutely continuous, so is
$r^{2-d}$, and integrating from zero to $\lambda$ yields
$r(\lambda)^{2-d}\ge\lambda$.
At $\lambda=R^{2-d}$ it follows that $r(\lambda)\le R$. Since $E_R$ lies in
$\{U\ge R^{2-d}\}$, this proves the volume bound. The same bound on the
superlevel set follows from Tang and Wang's sharp weak estimate
for densities~\cite[Theorem~1.1, $s=2$]{tang} by smoothing the point
charges and passing to the limit~\cite[after Theorem~4]{expanded}.

It remains to treat equality. Suppose first that two marks lie at
different points $a$ and $b$. Consider the ray that starts at $a$ and points directly away
from $b$. At every point of this ray the distances to $a$ and to $b$ are
different. The compact set $E_R$ contains $a$. Let $y$ be the last point
of the ray that belongs to $E_R$. By continuity, $G(y)=R$. Because the distances
from $y$ to $a$ and to $b$ differ, the arithmetic--geometric mean
inequality is strict at $y$, so $U(y)>R^{2-d}$. A point on the ray just beyond $y$ therefore
has both $G>R$ and $U>R^{2-d}$, and by continuity both inequalities
hold on a small open ball about it. This ball lies in the superlevel set
but outside $E_R$. Thus $E_R$ has strictly smaller volume than
the superlevel set $\{U\ge R^{2-d}\}$, and hence volume strictly less
than $\omega_dR^d$. If instead all the marks coincide at $a$, then
$G(x)=|x-a|$ and $E_R$ is the ball of radius $R$ about $a$, of volume
exactly $\omega_dR^d$.
\qed

\subsection*{Second proof: combining electrostatics and isoperimetric geometry}
We treat $E_R$ and a ball of radius $R$ as conductors. Using Clark and Laugesen's logarithmic moment inequality, we show that,
when both conductors are held at unit potential, $E_R$ carries at most
as much charge as the ball. Newtonian capacity measures the charge that
a conductor carries at unit potential.
By the isocapacitary inequality, a region with at most the ball's capacity
also has at most the ball's volume.
The compact set $E_R$ contains a ball and hence has positive Newtonian
capacity. Let $c$ be the radius of a ball of the same capacity and
let $\nu$ be the Newtonian equilibrium probability measure of $E_R$,
the distribution of one unit of charge on $E_R$ that minimizes its Newtonian energy.
For a ball, this equilibrium measure is the uniform measure on its boundary sphere.
Applying Theorem~1.1(ii) of Clark and Laugesen~\cite{clark}, with
the origin moved to $a_j$, gives
$\int\log |x-a_j|\,d\nu(x)\ge\log c$. Multiplying by the weights $w_j$
and summing over $j$ gives
\[
 \log c \le \int_{E_R}\log G(x)\,d\nu(x) \le \log R.
\]
The second inequality holds because $G\le R$ on $E_R$.
The classical isocapacitary inequality
(see~\cite[\S1]{capacity}) gives $\vol(E_R)\le\omega_d c^d$.
That inequality is stated for bounded open sets. For a compact set, apply
it to bounded open neighborhoods of the set and take the infimum of their
capacities. Since Newtonian capacity is outer regular, this infimum is the
capacity of the compact set. We use the resulting inequality for compact
sets here and in the inradius argument below.

Since $c\le R$, the isocapacitary inequality gives the volume bound
$\vol(E_R)\le\omega_dR^d$. For the equality case, suppose $\vol(E_R)=\omega_d R^d$. Then $c=R$, so both inequalities in the last display are equalities.
Each inequality $\int\log|x-a_j|\,d\nu(x)\ge\log c$ enters the sum with a positive weight, so each of them is an equality as well. By Clark and
Laugesen~\cite[Theorem~1.1(iv)]{clark}, $E_R$ contains the entire
sphere of radius $R$ about
each $a_j$. Choose a unit vector $u$, and among the marks choose one, $a$,
for which $u\cdot a$ is largest. The point $a+Ru$ is at distance $R$ from
$a$. For every mark $b$ that lies at a different point we have
$u\cdot(a-b)\ge0$, and therefore
\[
 |a+Ru-b|^2=R^2+2R\,u\cdot(a-b)+|a-b|^2>R^2 .
\]
So if two marks lay at different points, the geometric mean $G(a+Ru)$
would exceed $R$. This contradicts the fact that $E_R$ contains the sphere
of radius $R$ about $a$.
\qed

\section{The largest inscribed ball near maximum volume}\label{sec:inradius}
Theorem~\ref{thm:volume} gives the exact maximum volume in every
dimension $d\ge3$. We now ask how large a ball must still fit inside a
region whose volume is just below that maximum. In this section we prove
the following, in three dimensions. If the volume of the region falls short
of the maximum $\omega_3R^3$ by a small fraction, then the region still
contains a ball whose radius falls short of $R$ by at most the same
fraction, to first order. The coefficient one is sharp.
The expanded paper includes this three-dimensional proof and then
extends the estimate to higher dimensions, where the sharp coefficient is
$1/(d-2)$~\cite[Theorems~2 and~3]{expanded}.

The finitely many weighted marks may be replaced by any compactly
supported Borel probability measure $\mu$ on $\R^3$. We call $\mu$
a \emph{distribution of marks}.
The finite configuration in Theorem~\ref{thm:volume} corresponds to
$\mu=\sum_j w_j\delta_{a_j}$, where $\delta_a$ is the unit mass at $a$,
and $G_\mu$ below is then the weighted geometric mean $G$ of that
theorem. Set
\[
 G_\mu(x)=\exp\!\int\log|x-a|\,d\mu(a),\qquad
 E_R=\{x:G_\mu(x)\le R\},\qquad \exp(-\infty)=0 .
\]
The integral $\int\log|x-a|\,d\mu(a)$ is the decreasing limit, as
$M\to\infty$, of the continuous functions
$\int\max(\log|x-a|,-M)\,d\mu(a)$. Thus $G_\mu$ is a measurable
function and $E_R$ is a measurable set. The set $E_R$ is bounded because $\mu$ has compact support.
Write $\rho$ for the \emph{inradius} of $E_R$, the supremum of the radii
of balls contained in $E_R$, taking $\rho=0$ if none fits. Write $|A|$
for the volume of a set $A$, and define the fractional volume deficit by
$D=1-|E_R|/(\omega_3 R^3)$, where $\omega_3=4\pi/3$. Thus $D$ is the
fraction of the maximal volume that is missing, and $1-\rho/R$ is the
fraction of the maximal radius that is missing. At threshold one, the
argument with compact subsets given below shows that $|E_1|\le\omega_3$.
Rescaling does not change $D$. Hence $D\ge0$.

\begin{theorem}\label{thm:radius}
For each $R>0$,
\[
 \lim_{h\downarrow0}\ \sup_{\mu:\,0<D\le h}
 \frac{1-\rho/R}{D}=1 .
\]
The supremum ranges over all compactly supported probability measures
in $\R^3$, with no common bound on the radii of their supports. The same limit
holds if the supremum is taken only over finite sets of equally
weighted marks.
\end{theorem}

Here $h$ is the largest volume deficit allowed. The notation $h\downarrow0$ means that we lower this positive bound toward zero. As the missing fraction $D$ of the maximal volume shrinks to
zero, the missing fraction of the maximal radius is at most about $D$,
and the coefficient one in front of $D$ cannot be lowered.
In particular, given $\varepsilon>0$, every such region with sufficiently
small positive deficit satisfies $1-\rho/R\le(1+\varepsilon)D$.
In each fixed dimension $d>3$ the same statement holds
with the coefficient $1/(d-2)$ in place of one~\cite[Theorem~3]{expanded}.

Under the dilation $x\mapsto x/R$ of space and of the marks, every
distance is divided by $R$. Thus $G_\mu$ and $\rho$ are divided by
$R$, and $D$ stays fixed. We work at threshold one from now on.

\subsection*{Two marks approaching one another}
\begin{figure}[htbp]
\centering
\includegraphics[width=.90\linewidth]{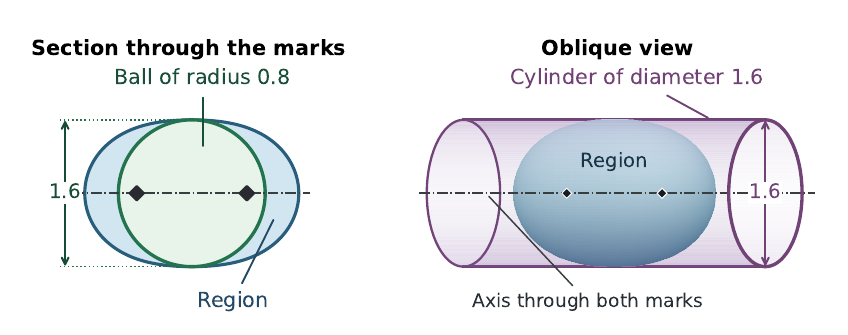}
\caption{Two marks $1.2$ units apart ($t=0.6$). The region consists of
the points whose distances to the two marks have product at most one.
A ball of radius $0.8$ fits inside it (left). The whole region fits
inside a cylinder of diameter $1.6$ about the line through the marks
(right). Any larger ball would be wider than this cylinder, wherever
its center lay, so $0.8$ is the largest possible radius.}\label{fig:ball}
\end{figure}

We begin with the example that shows why the coefficient one cannot be
lowered. Move two equally weighted marks toward each other. Their region
approaches the unit ball. We first find the largest ball that fits
inside the region, and then compare the fractional loss of radius with the
fractional loss of volume. Figure~\ref{fig:ball} shows one position along the way, with the
marks $1.2$ units apart.

Put mass $1/2$ at each of $\pm t e_1$, where
$e_1=(1,0,0)$ and $0<t<1/\sqrt{2}$. The squares of the two distances
from a point $x$ to the marks have arithmetic mean $|x|^2+t^2$. The product
of the two distances is the geometric mean of these squares, so it is at
most $|x|^2+t^2$, and this is at most one when $|x|^2\le1-t^2$.
So the ball of radius $\sqrt{1-t^2}$ about zero lies inside $E_1$. Let $s$ be the
coordinate of a point along the line through the marks, measured from their
midpoint, and let $b$ be its
distance from that line. The square of the product of its distances to the
two marks is
\[
 (b^2+t^2)^2+2s^2(b^2-t^2)+s^4 .
\]
If $b^2>1-t^2$, then $b^2>t^2$ since $t^2<1/2$. Then the terms
$2s^2(b^2-t^2)$ and $s^4$ are nonnegative, so the expression is at
least $(b^2+t^2)^2$, which exceeds one because $b^2+t^2>1$. Thus all of $E_1$ lies in the
cylinder of radius $\sqrt{1-t^2}$ about the line through the marks, and
no ball inside that cylinder, wherever its center lies, has a larger
radius. This proves $\rho=\sqrt{1-t^2}$.

\FloatBarrier

Jasion and Magnucki~\cite[(2.2)--(2.4), (3.1)--(3.3)]{jasion} computed
the volume of this region and its meridian curve, that is, its outline in
a plane through both marks (Figure~\ref{fig:ball}, left). The leading term of the volume loss can also be
found from the equation of the boundary in spherical coordinates. For a unit
vector $\theta$ put $u=\theta\cdot e_1$, and let $r$ be the distance from
the origin to the boundary point in the direction $\theta$. Then
$(r^2+t^2)^2-4r^2t^2u^2=1$. This is a quadratic equation in $r^2$ with
exactly one positive root, namely
\[
 r^2=t^2(2u^2-1)+\sqrt{1-4t^4u^2(1-u^2)}
     =1+t^2(2u^2-1)+O(t^4)
\]
uniformly in $u$. Integrating in spherical coordinates, along each ray from $0$ to
$r(\theta)$, shows that the volume fraction $|E_1|/\omega_3$ is the
mean of $r(\theta)^3$ over the unit sphere. By the expansion above,
$r(\theta)^3=1+\tfrac32t^2(2u^2-1)+O(t^4)$.
The mean of $u^2$ over the unit sphere is $1/3$, so the mean of
$2u^2-1$ is $-1/3$, and hence $D=t^2/2+O(t^4)$. Also
$1-\rho=1-\sqrt{1-t^2}=t^2/2+O(t^4)$. Their ratio therefore tends to one as $t\to0$, which gives
the lower bound for the supremum in Theorem~\ref{thm:radius}.

\begin{figure}[htbp]
\centering
\includegraphics[width=.90\linewidth]{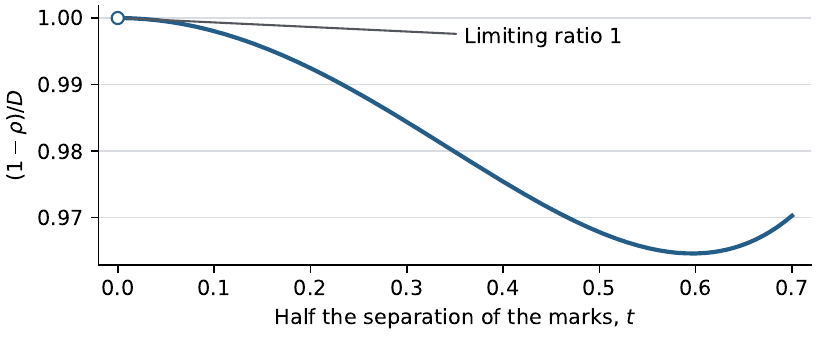}
\caption{Two equally weighted marks at distance $2t$ from each other, at
threshold one. The curve shows the missing fraction of the radius,
$1-\rho$, divided by the missing fraction of the volume, $D$. Both are
$t^2/2+O(t^4)$, so their ratio tends to one as the marks approach each
other (open circle).}
\label{fig:ratio}
\end{figure}
\FloatBarrier

\subsection*{A center for a large ball inside the region}
We now prove the upper bound in Theorem~\ref{thm:radius}. To find a large ball inside $E_1$ we need a good center. We choose it
by minimizing, over all points $z\in\R^3$, the \emph{cost}
$\int\log(1+|z-a|^2)\,d\mu(a)$. We write $J$ for the smallest value of
the cost:
\[
 J=\min_{z\in\R^3}\int\log(1+|z-a|^2)\,d\mu(a).
\]
The cost is a continuous function of $z$ and tends to infinity as
$|z|\to\infty$, so it attains its minimum. Let $z$ be a point where the cost attains its minimum. The gradient of
the cost vanishes there, so $\int(z-a)/(1+|z-a|^2)\,d\mu(a)=0$. Put
$M=\int(1+|z-a|^2)^{-1}d\mu(a)$. Jensen's inequality, applied to the
exponential function, gives $M\ge e^{-J}$.
Now take any $v$ with $|v|\le1$, and regard the quotient
$|z-a+v|^2/(1+|z-a|^2)$ as a function of the mark $a$. Since the cost
at $z$ equals $J$, the geometric mean of this quotient with respect to
$\mu$ is $e^{-J}G_\mu(z+v)^2$. The inequality between the geometric and
the arithmetic mean bounds it by the arithmetic mean of the quotient. The numerator equals
$|z-a|^2+2(z-a)\cdot v+|v|^2$. After division by $1+|z-a|^2$, the
middle term integrates to zero, because the gradient vanishes at $z$.
We obtain
\[
 e^{-J}G_\mu(z+v)^2
 \le\int\frac{|z-a+v|^2}{1+|z-a|^2}\,d\mu(a)
 =1-(1-|v|^2)M .
\]
Since $M\ge e^{-J}$, this gives $G_\mu(z+v)^2\le e^J-1+|v|^2$. The
right side is at most one when $|v|^2\le2-e^J$. So when $J<\log 2$,
the closed ball of radius $\sqrt{2-e^J}$ about $z$ is contained in $E_1$.
We now show that nearly maximal volume forces $J$ to be so small that
this ball gives $1-\rho\le D+o(D)$, with the same coefficient one in
front of $D$ as in the two-mark example.
It suffices to prove the following bound for every sequence of compactly
supported distributions of marks with positive deficits $D_j\to0$, where
$J_j$ denotes the smallest cost of the $j$th distribution:
\begin{equation}\label{eq:cost}
 \limsup_{j\to\infty}\frac{J_j}{\gamma_j}\le2,\qquad \gamma_j=-\log(1-D_j).
\end{equation}
Indeed, \eqref{eq:cost} forces $J_j\to0$, and the ball above then gives
$1-\rho_j\le1-\sqrt{2-e^{J_j}}=J_j/2+O(J_j^2)$, where $\rho_j$ is the
inradius for the $j$th distribution. Since also $\gamma_j/D_j\to1$,
this gives $\limsup_j(1-\rho_j)/D_j\le1$, the upper bound in
Theorem~\ref{thm:radius}.

The ball just constructed has its center at $z$, a point where the cost
is smallest. Its radius $\sqrt{2-e^J}$ depends only on the smallest
cost $J$, so we never need to know where $z$ lies. We only need to show
that $J$ is small. Since $J$ is the smallest value of the cost, the
cost at any point we choose is at least $J$. If some point has cost
$C<\log2$, then $J\le C$, and the ball about $z$ has radius at least
$\sqrt{2-e^C}$. We therefore evaluate the cost at a well-chosen \emph{trial point}.
The proof works with a sequence of distributions of marks, indexed by
$j$, and constructs the trial point in two steps. In the first step we
change coordinates. We take a compact subset of the region of nearly
full volume, and divide all coordinates by $c_j$, the radius of the
ball that has the same Newtonian capacity as this subset. We then
choose a point $y_j$ about which the logarithmic moment of the
equilibrium measure of the subset is small, and translate $y_j$ to the
origin. A point with original position $b$ then has the coordinate
$a=b/c_j-y_j$. In these coordinates the equilibrium measures
concentrate near the unit sphere. In the second step we choose a point
$z_j$ near the new origin about which one quadratic lower bound for the
logarithmic moment holds for all marks near the origin. The trial point
is the point with coordinate $z_j$, that is, the point with original
position $c_j(y_j+z_j)$.

\subsection*{Equilibrium measure of a nearly maximal region}
Let $\mu_j^0$ be any sequence of such distributions with positive deficits
$D_j\to0$, and put $\gamma_j=-\log(1-D_j)$. The $j$th region has volume $\omega_3(1-D_j)=\omega_3e^{-\gamma_j}$,
which is larger than $\omega_3e^{-\gamma_j-\gamma_j^2}$. So, by inner
regularity of Lebesgue measure, we may choose a compact subset $K_j$ of
the $j$th region with $|K_j|\ge\omega_3 e^{-\gamma_j-\gamma_j^2}$.
Let $c_j$ be the radius of the ball with the same Newtonian capacity
as $K_j$, and let $\nu_j^0$ be the Newtonian equilibrium probability measure of $K_j$. With the
kernel $|x-a|^{-1}$, the equilibrium potential is at most $1/c_j$
everywhere~\cite[Appendix A, Lemma A.1]{clark}. Jensen's inequality
then gives $\int\log|x-a|\,d\nu_j^0(x)\ge\log c_j$ for every $a$.
The supports of $\mu_j^0$ and $\nu_j^0$ are bounded for each $j$, and the negative part of
$\log r$ is at most $1/r$. The potential bound therefore allows us to
exchange the order of integration by Fubini's theorem. Averaging over the marks gives
$\log c_j\le\int\log G_{\mu_j^0}\,d\nu_j^0\le0$, where the last
inequality holds because $K_j$ lies in the region. Thus $c_j\le1$.
On the other hand, the isocapacitary inequality gives
$c_j\ge (|K_j|/\omega_3)^{1/3}$. Together with $c_j\le1$ and the choice of $K_j$, this gives
\[
 0\le\beta_j=-\log c_j\le(\gamma_j+\gamma_j^2)/3 .
\]
The same argument applies to any compact $K\subset E_1$ of positive
volume: the ball with the same capacity as $K$ has radius at most one.
Thus $|K|\le\omega_3$
by the isocapacitary inequality, and inner regularity gives $|E_1|\le\omega_3$ for any
compactly supported distribution of marks.

Write $\mu_j,\nu_j$ for the images of $\mu_j^0$ and $\nu_j^0$
under $x\mapsto x/c_j$. In these coordinates $x^*=x/c_j$ and
$a^*=a/c_j$ satisfy
\[
 |x^*-a^*|^{-1}=c_j|x-a|^{-1},\qquad
 \log|x^*-a^*|=\log|x-a|+\beta_j .
\]
From now on we drop the stars. Then $\int|x-a|^{-1}\,d\nu_j(x)\le1$,
and the function $g_j(a)=\int\log|x-a|\,d\nu_j(x)$ satisfies
$g_j\ge0$ and $\int g_j\,d\mu_j\le\beta_j$. Since the average of $g_j$
over the marks is at most $\beta_j$, there is a
point $y_j$ with $g_j(y_j)\le\beta_j+\gamma_j^2$. Translate both measures
by $-y_j$, and keep the names $\mu_j$, $\nu_j$ and $g_j$. From now on a
point with original position $b$ has the coordinate $a=b/c_j-y_j$.
The point $y_j$ is the origin, and a mark with coordinate $a$ has
original position $c_j(a+y_j)$.
The function $\phi(s)=\log s+s^{-1}-1$ is nonnegative, vanishes
only at one, and tends to infinity at both ends of $(0,\infty)$.
Since $\int\phi(|x-a|)\,d\nu_j(x)=g_j(a)+\int|x-a|^{-1}\,d\nu_j(x)-1$
and the middle integral is at most one, for each $a$
\[
 0\le \int\phi(|x-a|)\,d\nu_j(x)\le g_j(a).
\]
At $a=0$ the right side is at most $\beta_j+\gamma_j^2$, which tends to
zero. Outside any fixed annulus about the unit sphere, $\phi(|x|)$ is bounded
below by a positive constant. The mass of $\nu_j$ outside that annulus
therefore tends to zero.
The sequence $(\nu_j)$ is tight. Each weak limit is supported on the sphere, and,
because the Newtonian kernel is lower semicontinuous, its potential is at
most one everywhere. Its energy is therefore at most one. Among probability
measures supported on the unit sphere, the uniform probability $\sigma$
uniquely minimizes the energy, and its energy is
one~\cite[Appendix A]{clark}. Hence $\nu_j$ converges weakly to
$\sigma$.

\subsection*{Logarithmic moments about a common center}
The limiting sphere is the unit sphere about the point $y_j$, which is now the origin.
We now construct the point $z_j$. With $z_j$ we want one lower bound for $g_j(a)$, in terms of the
distance from $a$ to $z_j$, that holds both for marks $a$ near the
origin and for distant marks, so that we can average the bound over all
the marks.
We first treat marks whose distance from the origin is at least a fixed
positive number. Write
$H(s)=\int\log|\theta-se_1|\,d\sigma(\theta)$. For every $s>0$,
\begin{equation}\label{eq:sphere}
 H(s)>\tfrac16\log(1+s^2).
\end{equation}
Indeed, regard $H(|x|)$ as a radial function of $x\in\R^3$. Inside the
unit sphere its Laplacian is $\int|\theta-se_1|^{-2}\,d\sigma(\theta)$,
where $s=|x|$. By Jensen's inequality this is at least $1/(1+s^2)$,
since $\int|\theta-se_1|^2\,d\sigma(\theta)=1+s^2$.
The radial Laplacian of the right side of~\eqref{eq:sphere} equals
$1/(1+s^2)-(2/3)s^2/(1+s^2)^2$. The two functions and their first
derivatives vanish at zero, and the Laplacian of $H$ exceeds the other
Laplacian by at least $(2/3)s^2/(1+s^2)^2$. Integrating twice,
using $\Delta f=s^{-2}(s^2 f')'$, shows that the difference
$H(s)-\frac16\log(1+s^2)$ is positive and strictly increasing for
$0<s<1$. The function $H$ is continuous at $s=1$, by the identity
$|\theta-se_1|^2=(1-s)^2+s|\theta-e_1|^2$ and the integrability of the
logarithm on the sphere. Hence \eqref{eq:sphere} also holds at $s=1$. For $s>1$, the identity
$H(s)=\log s+H(1/s)$ gives
\[
 H(s)-\tfrac16\log(1+s^2)
 =H(1/s)-\tfrac16\log(1+s^{-2})+\tfrac23\log s>0 .
\]

Let $(a_j)$ be a sequence of points, one for each $j$, that converges
to a point $a\ne0$; these $a_j$ are not the marks of
Theorem~\ref{thm:volume}. Then $\liminf_j g_j(a_j)\ge H(|a|)$. Weak
convergence alone does not give this, because the logarithm is
unbounded below near its pole $a_j$. So fix $0<\eta<1$, write
$s=|x-a_j|$, and replace $\log s$ by the truncated function
$\max(\log s,\log\eta)$. This function is continuous and bounded
below, and the measures $\nu_j$ translated by $-a_j$ converge weakly to
$\sigma$ translated by $-a$. Hence the lower limit of the truncated
integrals is at least the truncated integral for $\sigma$, which is at
least $H(|a|)$. The truncation changes the integrand only where
$s<\eta$, and there the change is at most
$|\log s|\le C/\sqrt{s}\le C\sqrt{\eta}/s$. Since the inverse
distance has integral at most one against $\nu_j$, the truncation
raises each integral by at most $C\sqrt{\eta}$, uniformly in $j$ and in
the point $a_j$. Letting $\eta$ tend to zero proves the claim.

Fix $0<\delta<A$. For all sufficiently large $j$ we have
$g_j(a)\ge\frac16\log(1+|a|^2)$ throughout the annulus
$\delta\le|a|\le A$. Otherwise there would be points $a_j$ of the
annulus, for infinitely many $j$, with
$g_j(a_j)<\frac16\log(1+|a_j|^2)$. A subsequence would converge to a
point $a$ of the annulus, and the lower limit just proved would give
$H(|a|)\le\frac16\log(1+|a|^2)$, contrary to~\eqref{eq:sphere}.
The same bound holds for $|a|>A$ when $A$ is
large. Indeed $\nu_j(B_2)\to1$, where $B_2$ is the radius-two ball
about zero. For $|a|>3$,
\[
 g_j(a)\ge\nu_j(B_2)\log(|a|-2)-C\sqrt{\nu_j(B_2^c)} .
\]
Here the first term comes from $B_2$, where $|x-a|\ge|a|-2$. The second
term bounds the contribution of the complement of $B_2$: by the
Cauchy--Schwarz inequality and $(\log^-s)^2\le C/s$,
where $\log^-s=\max(0,-\log s)$, the negative part of the logarithm
contributes at most $C\sqrt{\nu_j(B_2^c)}$. As $|a|\to\infty$, the ratio $\log(|a|-2)/\log(1+|a|^2)$ tends to
$1/2$, which is larger than $1/6$, while $\nu_j(B_2)\to1$ and the error
term tends to zero. This proves the bound
for all $|a|\ge\delta$ once $j$ is sufficiently large.

For marks close to zero, we integrate $\phi(|x-a|)$ against $\nu_j$
only over the shell $1-\delta\le|x|\le1+\delta$, and we denote this
restricted integral by $F_j(a)$.
Since $\phi\ge0$, restricting the integral can only lower it, so
$0\le F_j\le g_j$.
On this shell the Hessian of the integrand is close to the orthogonal
projection onto the radial direction. Averaging these projections over
the sphere and applying Taylor's formula will give the coefficient
$1/6$. For $|a|\le\delta<1/8$ the integrand
has Hessian in $a$ equal to $\theta\theta^{\mathsf T}+O(\delta)$
in operator norm, with $\theta=x/|x|$. Indeed, put $s=|x-a|$ and
$u=(x-a)/s$. The Hessian has eigenvalue $\phi''(s)$ in direction
$u$ and $\phi'(s)/s$ in the orthogonal directions. On this shell
$|s-1|\le2\delta$ and $u=\theta+O(\delta)$. The stated estimate
follows from $\phi'(1)=0$ and $\phi''(1)=1$. The integral of $\theta\theta^{\mathsf T}$ against $\nu_j$ over the
shell tends to its integral against $\sigma$, because $\nu_j$ converges
weakly to $\sigma$ and $\sigma$ gives the boundary of the shell zero
mass. Rotational
symmetry makes this average a scalar matrix and its trace is one, so the
average is $I/3$. The quadratic term of Taylor's formula carries the factor $1/2$,
which turns $1/3$ into $1/6$.
Consequently, with $\delta$ fixed first and $j$ then tending to
infinity,
\[
 \nabla^2F_j\ge2b_j I\quad\text{on the ball }|a|\le\delta,\qquad
 b_j=\tfrac16-O(\delta)-o_j(1)>0 .
\]

Choose $z_j$ to minimize $F_j$ on the closed ball $|a|\le\delta$. Since
$z_j$ is a minimizer, the one-sided derivative of $F_j$ at $z_j$ along the
segment from $z_j$ to any point $a$ of the ball is nonnegative, even when
$z_j$ lies on the boundary of the ball.
Taylor's theorem along that segment gives
$F_j(a)\ge F_j(z_j)+b_j|a-z_j|^2$, and so, since $g_j\ge F_j$,
$g_j(a)\ge F_j(z_j)+b_j|a-z_j|^2$. Since $F_j(z_j)\ge0$, taking
$a=0$ gives $b_j|z_j|^2\le g_j(0)\to0$. At fixed small $\delta$,
$b_j$ stays bounded below by a positive constant, so $z_j\to0$.
For $|a|\le\delta$ we therefore have
$g_j(a)\ge b_j|a-z_j|^2\ge b_j\log(1+|a-z_j|^2)$.
Outside the ball, put
$L(a)=\log(1+|a|^2)$. This function is $1$-Lipschitz, so for
$|a|\ge\delta$,
\[
 L(a-z_j)\le L(a)+|z_j|\le(1+q_j)L(a),
 \qquad q_j=\frac{|z_j|}{\log(1+\delta^2)} .
\]
Thus, for $|a|\ge\delta$ and all sufficiently large $j$, the bound
$g_j(a)\ge\frac16L(a)$ proved above for $|a|\ge\delta$, which we call
the \emph{exterior bound}, gives $g_j(a)\ge L(a-z_j)/[6(1+q_j)]$. For fixed $\delta$, $q_j\to0$.
Set
\[
 k_j=\min\bigl\{b_j,\ 1/[6(1+q_j)]\bigr\}.
\]
The interior and exterior bounds together give, for every $a$,
\[
 g_j(a)\ge k_j\log(1+|a-z_j|^2).
\]
For fixed small $\delta$ the lower limit of $k_j$ as $j\to\infty$ is at
least $1/6-C\delta$, because $b_j=1/6-O(\delta)-o_j(1)$ and $q_j\to0$.

Let $J_j$ be the smallest cost for the original distribution $\mu_j^0$.
We bound it by the cost at the trial point $c_j(y_j+z_j)$. A mark with
coordinate $a$ lies at distance $c_j|a-z_j|$ from the trial point in the
original coordinates, and $c_j\le1$. Therefore
\[
 J_j\le\int\log(1+c_j^2|a-z_j|^2)\,d\mu_j(a)
 \le k_j^{-1}\int g_j\,d\mu_j\le\beta_j/k_j.
\]
Since $\beta_j\le(\gamma_j+\gamma_j^2)/3$, dividing by $\gamma_j$ and
taking the upper limit in $j$ at fixed $\delta$ gives
$\limsup_j J_j/\gamma_j\le(1/3)/(1/6-C\delta)$. Letting $\delta$ tend to
zero gives~\eqref{eq:cost}. The ball constructed above shows that the inradius $\rho_j$ for
$\mu_j^0$ is at least $\sqrt{2-e^{J_j}}$ once $J_j<\log2$. Together
with~\eqref{eq:cost} this gives
$\limsup_j(1-\rho_j)/D_j\le1$. In the example of two approaching marks
the ratio $(1-\rho)/D$ tends to one as $D\to0$, so for every $h>0$ the
supremum over $0<D\le h$ is at least one. This proves Theorem~\ref{thm:radius}. \qed

\section*{Discussion}
Extending P\'olya's planar theorem, we proved that in every dimension
$d\ge3$ the largest possible volume of the region is that of the unit
ball, attained only when all marks coincide. We generalized this result to weighted marks. Our proof
corrects Erd\H{o}s's 1976 report of a two-point counterexample in three
dimensions by showing that every pair of distinct marks gives strictly
less volume than the unit ball.
In three dimensions we also showed that, as the volume approaches its
maximum, the worst possible fractional loss of inradius agrees to first
order with the fractional loss of volume (extended to every dimension
$d\ge3$ in the expanded paper~\cite{expanded}, with the coefficient
$1/(d-2)$).

These results suggest several further questions. First, fix a dimension
$d\ge3$ and let $\varepsilon$ tend to zero. Among regions at threshold one
with at least $(1-\varepsilon)$ times the volume of the unit ball, the
sharp lower bound for the inradius is
$1-\varepsilon/(d-2)+o(\varepsilon)$. This is
Theorem~\ref{thm:radius} when $d=3$, and the expanded
paper~\cite{expanded} proves it for every $d\ge3$. What is the next term
of this expansion? Second, in each such
dimension, two equally weighted marks approaching one another attain this
first-order rate. Which other arrangements of marks attain it? Third, our
estimate fails in the plane. Already for two marks there, the fractional
loss of inradius is asymptotically the square root of the fractional loss
of area, which is much larger~\cite{expanded}. For a fixed number of
equally weighted marks in the plane, what is the sharp bound on the
fractional loss of inradius as the fractional loss of area tends to zero?

\section*{Acknowledgments}
The author thanks George C. \c{T}urca\c{s} for helpful feedback on the presentation of this paper.
This work was done overwhelmingly by AI models, steered by the author in a continuous critical dialogue, variously with Anthropic's Claude, OpenAI's ChatGPT and Google's Gemini. The author takes full responsibility for the paper.

\end{document}